\documentclass[11pt]{article}

\usepackage[margin=1in]{geometry}
\usepackage{amsmath, amssymb, amsthm}
\usepackage{graphicx}
\usepackage[ruled,vlined,linesnumbered]{algorithm2e}
\usepackage[colorlinks=true,linkcolor=blue,citecolor=blue,urlcolor=blue]{hyperref}
\usepackage{booktabs}
\usepackage{authblk}
\usepackage{microtype}

\numberwithin{equation}{section}

\newtheorem{theorem}{Theorem}[section]
\newtheorem{corollary}[theorem]{Corollary}
\newtheorem{proposition}[theorem]{Proposition}

\newtheorem{definition}[theorem]{Definition}
\newtheorem{remark}[theorem]{Remark}

\title{Deterministic Kernel-Energy-Adapted Sampling for Subspaces Spanned by Wavelets}

\author[1]{Gil Shabat\thanks{Email: \href{mailto:gil.shabat@cs.tau.ac.il}{\texttt{gil.shabat@cs.tau.ac.il}}. This work was initiated while the author was at Tel Aviv University and completed independently.}}
\author[1]{Amir Averbuch}
\affil[1]{School of Computer Science, Tel Aviv University, Tel Aviv 69978, Israel}

\date{}

\begin{document}

\maketitle

\begin{abstract}The classical Shannon--Nyquist sampling theorem can be viewed as a special case
  of a Reproducing Kernel Hilbert Space (RKHS) framework in which reconstruction depends
  on the chosen basis and on sample locations determined by the reproducing kernel. We
  develop this framework for a finite-dimensional subspace spanned by compactly supported
  wavelets, denoted as a wavelet subspace. Because the reproducing kernel diagonal is
  highly non-uniform for non-Haar wavelets, uniform sampling at the critical rate produces
  nearly singular frame operators. We propose a deterministic, optimization-free sampling
  algorithm that places $M$ samples at equal-probability quantiles of the normalized kernel
  energy density. It reduces to uniform sampling in the Fourier (Shannon) case, and to the
  midpoint grid, an instance of the optimal semi-uniform family, for Haar wavelets. For
  Haar wavelets, we prove via a parallelogram-law induction that semi-uniform sampling
  yields a tight frame. More generally, we establish that a quadrature-weighted frame
  operator derived from the sampling density satisfies an $O(N^2/M^2)$ near-tightness
  bound for an $N$-dimensional wavelet subspace, extending the Haar result to sufficiently
  regular wavelets, recovering exact tightness for Haar as a special case, and guaranteeing
  a non-degenerate frame whenever the kernel energy is bounded away from zero. Numerical
  experiments across five wavelet families demonstrate condition-number improvements over
  uniform sampling of up to 5 orders of magnitude at critical rates, enabling stable
  reconstruction where uniform sampling fails.

\end{abstract}

%% ====================================================================
\section{Introduction}\label{sec:intro}
%% ====================================================================

The problem of sampling and reconstructing signals from a discrete set of measurements 
is central, for example, in signal processing, numerical analysis and approximation theory. The classical Shannon--Nyquist theorem guarantees perfect reconstruction of bandlimited signals in $[-\Omega, \Omega]$ from uniform samples at rate $2\Omega$, with the Sinc kernel as the reproducing kernel of the Paley--Wiener space. This result was generalized to shift-invariant spaces~\cite{unser} and to nonuniform sampling~\cite{aldroubi2001}. However, both Shannon's theorem and its shift-invariant extensions remain fundamentally tied to the Fourier basis.

A natural question is whether sampling and reconstruction can be formulated for other bases. In particular, wavelet bases are better suited to signals with local non-stationary structure. The reproducing kernel Hilbert space (RKHS) framework~\cite{nashed} provides an answer that the sampling problem is equivalent to a \textit{frame condition} on the RKHS $K(x,y)$ that is evaluated at the sample points. Shannon's theorem is recovered as a special case where $K$ is the Sinc kernel and the frame is tight (see Section~\ref{sec:shannon}). In this generalized framework, two fundamental principles emerge:
\begin{enumerate}
\item \textbf{Reconstruction depends on the assumed basis.} A signal $f$ that admits a finite expansion in one basis (e.g., Haar wavelets) may require infinitely many terms in another (e.g., Fourier). The RKHS kernel $K_N(x,y) = \sum_n \psi_n(x)\psi_n(y)$ encodes the reconstruction basis. Using the ``wrong'' kernel (e.g., the Sinc kernel for a piecewise-constant signal) yields aliasing-like artifacts even if sufficient samples are available.
\item \textbf{Where to sample depends on the wavelet.} Unlike the Fourier case, where uniform sampling is optimal by symmetry, wavelet subspaces\footnote{Wavelet subspaces are subspaces of the Hilbert space of square-integrable functions that are spanned by a set of wavelets.} require samples that cover the full wavelet support $[0, L]$, and the optimal sample distribution depends on the wavelet's filter structure through the kernel energy $e(x) = K_N(x,x)$.
\end{enumerate}

For wavelet subspaces, a sampling theorem was established for a single-scale subspace $V_0 = \mathrm{span}\{\varphi(t - n)\}$~\cite{walter}, observing that the Sinc function is itself a scaling function. This was extended to non-integer shifts using the Zak transform~\cite{janssen}. These works, however, restrict attention to a single resolution level and do not address the multiscale setting where $V_N = \mathrm{span}\{\psi_0, \ldots, \psi_{N-1}\}$ spans scaling and wavelet functions across several levels. In this paper, we extend the RKHS sampling framework to such multiscale wavelet subspaces, showing that semi-uniform sampling on Haar subspaces yields a tight frame ($\kappa = 1$, where $\kappa$ denotes the frame condition number), and that general orthogonal wavelets produce near-tight frames under adapted sampling on the full wavelet support $[0, L]$.

A key finding is that samples must cover the full wavelet support $[0, L]$, where $L$ is determined by the wavelet's filter length. For wavelets with long filters (e.g., db6 with $L = 11$), uniform sampling on $[0, L]$ at the critical rate, where $M = N$ samples are taken for an $N$-dimensional subspace, produces severely ill-conditioned frames ($\kappa > 10^5$), because the reproducing kernel energy
\begin{equation}\label{eq:energy_def}
e(x) = K_N(x,x) = \sum_{n=0}^{N-1} |\psi_n(x)|^2
\end{equation}
is concentrated near the beginning of the support with near-zero tails. Uniform samples placed in the low-energy region carry essentially no information about $V_N$, making stable reconstruction impossible.

The energy $e(x)$ in Eq.~\eqref{eq:energy_def} is well studied in other contexts. In randomized numerical linear algebra, the \textit{leverage scores}~\cite{mahoney} of a discretized basis matrix are precisely the values of $e(x)$ on the grid, and sampling proportionally to leverage scores yields near-optimal approximation guarantees. In approximation theory, the \textit{Christoffel function}~\cite{nevai} $\Lambda_N(x) = 1/K_N(x,x) = 1/e(x)$ governs the stability of polynomial interpolation, and sampling proportionally to $1/\Lambda_N$ is near-optimal for weighted least-squares~\cite{cohen2017}. Optimal convergence rates for leverage-score sampling in general RKHS were recently proved in~\cite{chatalic2025}. However, these works use \textit{randomized} sampling, where points are drawn i.i.d.\ from the leverage-score distribution, so each run yields a different grid with no guarantee against clustering or gaps. By contrast, in wavelet-based signal processing, one typically wants a single sampling grid that is designed once, reused across acquisitions and comes with deterministic conditioning guarantees. Random sampling does not meet this requirement.

In this paper, we propose a \textit{deterministic} alternative that places $M$ samples at equal-probability quantiles of the normalized kernel energy density. This CDF-quantile inversion produces a reproducible structured grid in $O(n_{\mathrm{grid}} \cdot N)$ time that is independent of $M$, with no iterative optimization. The application to wavelet RKHS is new, since the compact support and filter structure of wavelets create extreme energy non-uniformity (ratios $e_{\max}/e_{\min} > 10^4$ are typical for db6) that is qualitatively different from the moderate non-uniformity encountered in polynomial or Gaussian kernel spaces.

Throughout, $N$ denotes the dimension of the wavelet subspace $V_N$, $M$ the number of point samples and $S = \boldsymbol{\Phi}^\top \boldsymbol{\Phi} \in \mathbb{R}^{N \times N}$ the frame operator matrix associated with the $M \times N$ sampling matrix $\boldsymbol{\Phi}$ (defined formally in Section~\ref{sec:prelim}), with condition number $\kappa(S)$. Our contributions are:
\begin{enumerate}
\item A deterministic algorithm for kernel-energy-adapted sampling in wavelet subspaces (Algorithm~\ref{alg:adapted}), with a per-sample energy bound (Proposition~\ref{prop:info});
\item A proof that semi-uniform sampling on Haar subspaces yields a tight frame with $\kappa = 1$ (Theorem~\ref{thm:haar}), and that the adapted algorithm recovers this optimal grid (Corollary~\ref{cor:haar});
\item A near-tight weighted frame theorem (Theorem~\ref{thm:weighted}) such that $\|S_w - I\| = O(N^2/M^2)$ for sufficiently regular wavelets, where $S_w$ is a weighted frame operator with quadrature weights derived from the sampling density, with a non-degeneracy guarantee (Proposition~\ref{prop:nondegen}) and exact tightness for Haar as a special case;
\item Numerical evidence across 5 wavelet families demonstrating that adapted sampling reduces the condition number $\kappa(S)$ by up to 5 orders of magnitude relative to uniform sampling at or near the critical rate $M = N$.
\end{enumerate}

%% ====================================================================
\section{Preliminaries}\label{sec:prelim}
%% ====================================================================

\subsection{Wavelet RKHS and frame condition}

Let $\psi$ be a compactly supported wavelet with support $[0, L]$ generating a multiresolution analysis (MRA) $\{V_j\}_{j \ge 0}$~\cite{daubechies,mallat}. The $N$-dimensional subspace
$V_N \triangleq \mathrm{span}\{\psi_0, \ldots, \psi_{N-1}\}$
contains the scaling function and wavelets up to a finite scale. We denote the orthonormal basis in lexicographic order by $\{\psi_n\}_{n=0}^{N-1}$, where $\psi_0$ is the scaling function and $\psi_n$ for $n \ge 1$ are wavelet functions at successive scales. Its reproducing kernel is
\begin{equation}\label{eq:kernel}
K_N(x,y) \triangleq \sum_{n=0}^{N-1} \psi_n(x)\,\psi_n(y).
\end{equation}
By the reproducing property, $f(\tau) = \langle f, K_N(\tau, \cdot) \rangle$ for any $f \in V_N$. The RKHS-based sampling framework~\cite{nashed} establishes that $f$ can be reconstructed from point samples $\{f(\tau_m)\}$ if and only if $\{K_N(\tau_m, \cdot)\}_{m=0}^{M-1}$ constitutes a frame~\cite{duffin,christensen} for $V_N$ such that
\begin{equation}\label{eq:frame}
A\,\|f\|^2 \le \sum_{m=0}^{M-1} |f(\tau_m)|^2 \le B\,\|f\|^2, \qquad A, B > 0.
\end{equation}

Given samples $\mathcal{T} = \{\tau_0, \ldots, \tau_{M-1}\}$, define the sampling matrix $\boldsymbol{\Phi} \in \mathbb{R}^{M \times N}$ with entries $\Phi_{m,k} = \psi_k(\tau_m)$. For a signal $f = \sum_n c_n \psi_n \in V_N$, let $\mathbf{c} = (c_0, \ldots, c_{N-1})^\top$ be its coefficient vector and $\mathbf{y} = (f(\tau_0), \ldots, f(\tau_{M-1}))^\top = \boldsymbol{\Phi}\,\mathbf{c}$ the sample vector. The frame operator matrix $S \triangleq \boldsymbol{\Phi}^\top \boldsymbol{\Phi} \in \mathbb{R}^{N \times N}$ has eigenvalues $\lambda_{\min}(S) = A$, $\lambda_{\max}(S) = B$, and reconstruction via the pseudo-inverse $\hat{\mathbf{c}} = \boldsymbol{\Phi}^+ \mathbf{y}$ amplifies noise by at most the condition number $\kappa(S) = B/A$.

In the function space $V_N$, the frame operator acts as $\mathcal{S}f(x) = \sum_{m=0}^{M-1} \langle f, K_N(\tau_m, \cdot)\rangle\,K_N(\tau_m, x) = \sum_{m=0}^{M-1} f(\tau_m)\,K_N(\tau_m, x)$, and $f$ is reconstructed via the dual frame $\{\tilde{k}_m = \mathcal{S}^{-1} K_N(\tau_m, \cdot)\}$ by
\begin{equation}\label{eq:recon_cwt}
f(x) = \sum_{m=0}^{M-1} f(\tau_m)\,\tilde{k}_m(x).
\end{equation}
When the sampling set $\mathcal{T}$ produces a \textit{tight} frame ($A = B$), $\mathcal{S} = A I$ and the dual frame is simply a rescaled copy of the kernel evaluations, $\tilde{k}_m(x) = \frac{1}{A} K_N(\tau_m, x)$. Normalizing to $A = 1$, reconstruction simplifies to a direct kernel projection:
\begin{equation}\label{eq:tight_recon}
f(x) = \sum_{m=0}^{M-1} f(\tau_m)\, K_N(\tau_m, x).
\end{equation}
This matrix-free reconstruction ensures numerical stability, since no pseudo-inverse or frame operator inversion is needed, and eliminates noise amplification.

\subsection{Shannon--Nyquist as a special case}\label{sec:shannon}

The RKHS framework generalizes the classical Shannon--Nyquist theorem. Consider the Paley--Wiener space $\mathrm{PW}_\Omega$ of bandlimited functions on $[-\Omega, \Omega]$. By using the inverse Fourier transform, point evaluation becomes an inner product in the frequency domain $f(\tau_n) = \langle \hat{f},\, e^{i\tau_n \omega}\rangle_{[-\Omega,\Omega]}$. The frame condition on $\{e^{i\tau_n \omega}\}$ is
\[
A\|\hat{f}\|^2 \le \sum_{\tau_n \in \mathcal{T}} |\langle \hat{f},\, e^{i\tau_n \omega}\rangle|^2 \le B\|\hat{f}\|^2.
\]
Choosing $\tau_n = n\pi/\Omega$ makes the exponentials orthogonal on $[-\Omega, \Omega]$, producing a tight frame with the dual $\widetilde{e^{i\tau_n\omega}} = \frac{1}{2\Omega}e^{-i\tau_n\omega}$. Substituting this dual into the dual-frame reconstruction formula (Eq.~\eqref{eq:recon_cwt}) and applying the inverse Fourier transform recovers exactly the Shannon interpolation:
\begin{equation}\label{eq:shannon}
f(x) = \sum_{n=-\infty}^{\infty} f\!\left(\frac{n\pi}{\Omega}\right) \frac{\sin(n\pi - \Omega x)}{n\pi - \Omega x}.
\end{equation}
The reproducing kernel of $\mathrm{PW}_\Omega$ is $K(x,y) = \frac{\sin\Omega(x-y)}{\pi(x-y)}$, and the kernel energy $e(x) = K(x,x) = \Omega/\pi$ is \textit{constant}, just as for Haar wavelets. This explains why uniform sampling is optimal for bandlimited signals: both Fourier and Haar cases have constant kernel energy and adapted sampling reduces to uniform sampling (Corollary~\ref{cor:haar}).

The wavelet generalization replaces $\mathrm{PW}_\Omega$ with the wavelet subspace $V_N$ and the Sinc kernel with $K_N(x,y) = \sum_n \psi_n(x)\psi_n(y)$. The key difference between Fourier/Haar and general wavelet cases is that for non-Haar wavelets, $e(x)$ is \textit{not} constant, so uniform sampling is no longer optimal. This motivates the adapted strategy in Section~\ref{sec:method}.

\subsection{The role of wavelet support}\label{sec:support}

For a wavelet with compact support $[0, L]$, the MRA basis functions $\psi_{j,k}(x) = 2^{j/2}\,\psi(2^j x - k)$ are supported on sub-intervals of $[0, L]$. The reproducing kernel $K_N(x,y)$ is therefore non-trivial only for $x, y \in [0, L]$: samples placed outside this interval carry no information about $f \in V_N$. This leads to a fundamental sampling principle:

\begin{remark}[Support-adapted sampling]\label{rem:support}
For a wavelet with support length $L$, the sampling grid $\mathcal{T}$ must cover $[0, L]$. With $M$ uniformly spaced samples, the effective density is $M/L$ samples per unit length. To achieve $N$ independent measurements, one needs $M \ge N$ samples over $[0, L]$, so the minimum density is $N/L$.
\end{remark}

Remark~\ref{rem:support} is the wavelet analogue of the Nyquist rate and of the Landau density conditions for sampling and interpolation~\cite{landau}. Just as Fourier sampling requires a rate proportional to $2\Omega$, wavelet sampling requires a density proportional to $N/L$. For Haar ($L = 1$), at least $N$ samples must cover $[0, 1]$. For db4 ($L = 7$), the same $N$ samples must be spread over $[0, 7]$.

\subsection{The uniform sampling problem}\label{sec:uniform_problem}

For Haar wavelets, the kernel energy $e(x)$ is constant on $[0, 1]$ and uniform sampling at $M = N$ yields a tight frame ($\kappa = 1$, see Theorem~\ref{thm:haar}), provided that the grid respects the dyadic structure, i.e., places exactly one sample per finest-scale sub-interval. The semi-uniform/midpoint family of Theorem~\ref{thm:haar} formalizes this constraint and constant $e(x)$ ensures that the adapted algorithm picks a member of this family automatically. For general wavelets with $L > 1$, the basis functions have overlapping, non-uniform supports, making $e(x)$ highly variable. Fig.~\ref{fig:energy} illustrates this for db4 ($L = 7$): the energy is concentrated in roughly the first third of the support with near-zero values in the tail. Uniform samples that are placed in the low-energy region are essentially blind to $V_N$, causing the lower frame bound $A$ to collapse and the condition number to exceed $10^5$.

%% ====================================================================
\section{Kernel-energy-adapted sampling}\label{sec:method}
%% ====================================================================

\subsection{Sampling via CDF-quantile inversion}\label{sec:algorithm}

The normalized kernel energy density and its cumulative distribution function (CDF) are
\begin{equation}\label{eq:density}
p(x) = \frac{e(x)}{\int_0^L e(t)\,dt}, \qquad P(x) = \int_0^x p(t)\,dt.
\end{equation}
The adapted sampling strategy places $M$ samples at equal-probability quantiles of $P$:
\begin{equation}\label{eq:quantile}
\tau_m = P^{-1}\!\left(\frac{m + \tfrac{1}{2}}{M}\right), \qquad m = 0, \ldots, M{-}1.
\end{equation}
The quantile midpoint offset $\tfrac{1}{2}$ ensures symmetric placement within each probability bin, analogous to midpoint quadrature. The full sampling procedure, which includes computing $e(x)$, constructing the CDF and inverting the quantiles, is summarized in Algorithm~\ref{alg:adapted}.

\begin{algorithm}[t]
\DontPrintSemicolon
\KwIn{Wavelet $\psi$, dimension $N$, samples $M$, grid size $n_{\mathrm{grid}}$}
\KwOut{Sample locations $\mathcal{T} = \{\tau_0, \ldots, \tau_{M-1}\}$}
\BlankLine
$L \leftarrow \text{support\_length}(\psi)$\;
$\boldsymbol{\Phi} \leftarrow [\psi_k(x_i)]$ on grid $x_i \in [0, L]$, $i = 1,\ldots,n_{\mathrm{grid}}$\;
$e_i \leftarrow \sum_{k=0}^{N-1} \Phi_{ik}^2$ \tcp*{kernel diagonal}
$P_i \leftarrow \sum_{j=1}^{i} e_j \,/\, \sum_{j=1}^{n_{\mathrm{grid}}} e_j$ \tcp*{discrete CDF}
\For{$m = 0, \ldots, M{-}1$}{
  $\tau_m \leftarrow \mathrm{interp}(P, x,\, (m{+}0.5)/M)$ \tcp*{quantile}
}
\Return $\mathcal{T}$\;
\caption{Kernel-Energy-Adapted Sampling}\label{alg:adapted}
\end{algorithm}

The computational cost is dominated by evaluating the $N$ basis functions on a fine grid of $n_{\mathrm{grid}}$ points, requiring $O(n_{\mathrm{grid}} \cdot N)$ operations, independent of $M$. The CDF construction and quantile interpolation add only $O(n_{\mathrm{grid}} + M)$. In practice, $n_{\mathrm{grid}} = 10{,}000$ suffices for all wavelets tested.

\subsection{Per-sample energy bound}\label{sec:info}

Proposition \ref{prop:info}, which follows directly from the reproducing property and from the Cauchy--Schwarz inequality, provides the theoretical basis for using $e(x)$ as a sampling density.

\begin{proposition}[Per-sample energy bound]\label{prop:info}
For any $\tau \in [0, L]$ and any $f \in V_N$ with $\|f\| = 1$ we have
\begin{equation}\label{eq:cs}
|f(\tau)|^2 = |\langle f, K_N(\tau, \cdot)\rangle|^2 \le \|K_N(\tau, \cdot)\|^2 = K_N(\tau, \tau) = e(\tau).
\end{equation}
The bound is tight. Equality holds for $f = K_N(\tau, \cdot)/\|K_N(\tau, \cdot)\|$.
\end{proposition}

\begin{proof}
The first equality is the reproducing property of $K_N$. The inequality satisfies Cauchy--Schwarz applied to the inner product $\langle f, K_N(\tau, \cdot)\rangle$ in $V_N$. For the norm computation
\[
\|K_N(\tau, \cdot)\|^2 = \langle K_N(\tau, \cdot), K_N(\tau, \cdot)\rangle = K_N(\tau, \tau) = \sum_{n=0}^{N-1} |\psi_n(\tau)|^2 = e(\tau).
\]
The equality case is immediate from the equality condition of Cauchy--Schwarz.
\end{proof}

Proposition~\ref{prop:info} shows that $e(\tau)$ is the maximum squared sample value that any unit-norm function in $V_N$ can attain at $\tau$. A location where $e(\tau) \approx 0$ is blind to the entire subspace: no function in $V_N$ can have a significant value there. Consequently, samples placed at such locations cannot contribute to the lower frame bound~$A$.

The adapted sampling strategy distributes measurement effort proportionally to $e(x)$, so that regions of high representational capacity receive more samples while near-zero energy regions are avoided. This ensures that every direction in $V_N$ is captured by the sampling set, preventing eigenvalue collapse in the frame operator.

\subsection{Connection to leverage scores and Christoffel functions}\label{sec:leverage}

The kernel diagonal $e(x) = K_N(x,x)$ connects to two well-studied quantities:

\paragraph{Leverage scores.}
For a discretized orthonormal basis matrix $\boldsymbol{\Psi}_{\mathrm{grid}} \in \mathbb{R}^{n_{\mathrm{grid}} \times N}$ on a fine grid $\{x_i\}_{i=1}^{n_{\mathrm{grid}}}$ with $\Delta x\,\boldsymbol{\Psi}_{\mathrm{grid}}^\top \boldsymbol{\Psi}_{\mathrm{grid}} \approx I$, the statistical leverage score of row~$i$ is proportional to~\cite{mahoney}
\[
\ell_i = (\boldsymbol{\Psi}_{\mathrm{grid}})_i\text{-row norm}^2 = \sum_{k=0}^{N-1} |\psi_k(x_i)|^2 = e(x_i).
\]
Randomized leverage-score sampling draws rows proportionally to $\{\ell_i\}$, achieving near-optimal low-rank approximations and least-squares solutions~\cite{mahoney}. However, each random draw produces a different irregular grid, making this approach unsuitable for applications that require a fixed, reproducible sampling design.

\paragraph{Christoffel functions.}
In approximation theory, the Christoffel function~\cite{nevai} is defined as $\Lambda_N(x) = 1/K_N(x,x) = 1/e(x)$. Sampling proportionally to $1/\Lambda_N(x) = e(x)$ yields near-optimal stability constants for least-squares polynomial approximation~\cite{cohen2017}. This result was extended to general RKHS in~\cite{chatalic2025}, establishing optimal convergence rates for leverage-score sampling in numerical integration.

\paragraph{Our contribution.}
The present work differs from both leverage-score sampling and Christoffel-function methods in three respects:
\begin{enumerate}
\item \textbf{Wavelet RKHS application.} We apply kernel-energy sampling to multiscale wavelet subspaces. In this setting, the compact support and filter structure of wavelets produce extreme energy non-uniformity ($e_{\max}/e_{\min} > 10^4$), far beyond what arises in polynomial or Gaussian kernel spaces, making adapted placement indispensable.
\item \textbf{Deterministic quantile placement.} Instead of random draws, we use CDF-quantile inversion (Eq.~\eqref{eq:quantile}) to produce a structured, reproducible grid. This is essential for reconstruction applications, where a fixed sampling grid must be designed once and reused.
\item \textbf{Dramatic practical impact.} At the critical rate $M = N$, uniform sampling produces near-singular frames ($\kappa > 10^5$) for all tested non-Haar wavelets, making reconstruction impossible. Adapted sampling reduces $\kappa$ by three to five orders of magnitude, enabling stable reconstruction at rates where uniform sampling fails entirely.
\end{enumerate}

\subsection{Comparison with D-optimal design and randomized sampling}\label{sec:comparison}

An alternative approach to sample placement is D-optimal experimental design~\cite{pukelsheim}, which selects sample locations to maximize $\det(\boldsymbol{\Phi}^\top \boldsymbol{\Phi}) = \prod_{i=1}^N \lambda_i(S)$. While the determinant criterion also aims at well-conditioned sampling, it differs from our approach in two important ways. First, D-optimal design is based on a combinatorial optimization over $\binom{|\mathrm{grid}|}{M}$ candidates, and even greedy approximations cost $O(M \cdot N^2)$ per step. Second, maximizing the determinant can sacrifice individual eigenvalues. The product $\prod_i \lambda_i$ can grow even as $\lambda_{\min}$ decreases, provided that other eigenvalues compensate.

Randomized leverage-score sampling~\cite{mahoney,chatalic2025} draws i.i.d.\ samples from the distribution $p(x) \propto e(x)$. While this achieves near-optimal guarantees \textit{in expectation}, each draw produces a different, irregular grid. For reconstruction tasks that require a fixed, reproducible sampling design, this non-determinism is a fundamental limitation.

Algorithm~\ref{alg:adapted} combines the statistical insight of leverage-score sampling with the reproducibility of a deterministic grid. The CDF-quantile construction ensures that each probability bin $[m/M,\, (m+1)/M]$ receives exactly one sample at its probability midpoint, preventing both clustering and gaps. The cost is $O(n_{\mathrm{grid}} \cdot N)$, which is independent of $M$ and linear in both $n_{\mathrm{grid}}$ and $N$, compared to the $O(M N^2)$-per-step (or worse) complexity of greedy D-optimal algorithms.

A further distinction concerns the optimization objective. Reconstruction stability is governed by the condition number $\kappa(S) = \lambda_{\max}/\lambda_{\min}$, which depends critically on the smallest eigenvalue. The adapted scheme prevents eigenvalue collapse by distributing samples according to the kernel energy, which directly supports $\lambda_{\min}(S)$. In contrast, D-optimality maximizes $\prod_i \lambda_i(S)$. This is a criterion that can tolerate a small $\lambda_{\min}$ if compensated by large remaining eigenvalues.

%% ====================================================================
\section{Theoretical results}\label{sec:theory}
%% ====================================================================

\subsection{Haar tight frame}\label{sec:haar}

The Haar wavelet provides a canonical example where adapted sampling reduces to semi-uniform sampling and the frame is provably tight.

\begin{definition}\label{def:haar}
The Haar wavelet functions on $[0, 1]$ are
$\psi_{m,n}(x) = 2^{m/2}\,\psi(2^m x - n)$, $m \in \mathbb{N}_0$, $0 \le n < 2^m$,
where $\psi(x) = -1$ for $0 \le x < \tfrac{1}{2}$, $\psi(x) = 1$ for $\tfrac{1}{2} \le x < 1$, and $\psi(x) = 0$ otherwise. Together with the constant scaling function $\psi_0(x) = 1$ on $[0, 1]$, the functions $\{\psi_n\}_{n=0}^{N-1}$ ($N = 2^{J+1}$) are arranged in lexicographic order and normalized so that $\|\psi_n\| = 1$.
\end{definition}

The semi-uniform sampling grid for $V_N$ ($N = 2^{J+1}$ for some level $J$) is constructed recursively: at each refinement step from $N$ to $2N$ basis functions, $N$ new sample points are interleaved between existing ones, so that every sub-interval at the finest scale contains exactly one sample point.

\begin{theorem}[Haar tight frame]\label{thm:haar}
For the Haar wavelet subspace $V_N$ with the semi-uniform sampling grid $\mathcal{T}$ of $M = N$ midpoints on $[0,1]$, the frame operator satisfies $S = NI$, i.e., $A = B = N$ and $\kappa(S) = 1$.
\end{theorem}

\begin{proof}
The proof is by induction on $N$ (a power of 2).

\textit{Induction statement.} For the semi-uniform grid $\mathcal{T}_N$ of $N$ midpoints:
\begin{equation}\label{eq:induction}
\sum_{n=0}^{N-1} |f(\tau_n)|^2 = N\,\|f\|^2,
\end{equation}
where $f = \sum_n c_n \psi_n \in V_N$.

\textit{Base case ($N = 1$).} $V_1 = \mathrm{span}\{\psi_0\}$ with $\psi_0 = 1$ on $[0,1]$. One sample at $\tau_0 = \tfrac{1}{2}$ yields $|f(\tau_0)|^2 = |c_0|^2 = \|f\|^2 = 1 \cdot \|f\|^2$.

\textit{Induction step ($N \to 2N$).} Add $N$ new samples that are interleaved between existing ones, giving $2N$ ordered points $\tau_0 < \cdots < \tau_{2N-1}$. By the kernel definition Eq.~\eqref{eq:kernel}, we get
\[
K_{2N}(\tau_n, y) = \underbrace{\sum_{k=0}^{N-1}\psi_k(\tau_n)\,\psi_k(y)}_{K_N(\tau_n,\,y)} + \sum_{m=N}^{2N-1} \psi_m(\tau_n)\,\psi_m(y).
\]
At the finest scale, each pair of consecutive samples $(\tau_{2k}, \tau_{2k+1})$ lies in the support of exactly one new wavelet $\psi_{N+k}$, with $L^2$-normalized values $\psi_{N+k}(\tau_{2k}) = -\sqrt{N}$ and $\psi_{N+k}(\tau_{2k+1}) = +\sqrt{N}$. Moreover, $K_N(\tau_{2k}, y) = K_N(\tau_{2k+1}, y)$ since the coarser-scale kernel is constant on the fine sub-interval. Setting $\alpha = f_N(\tau_{2k}) = \langle f, K_N(\tau_{2k}, \cdot)\rangle$ and $\beta = \sqrt{N}\,c_{N+k}$, the sample values for each pair become $\alpha - \beta$ and $\alpha + \beta$. By the parallelogram law,
\[
|\alpha - \beta|^2 + |\alpha + \beta|^2 = 2\alpha^2 + 2\beta^2 = 2|f_N(\tau_{2k})|^2 + 2N\,|c_{N+k}|^2.
\]
By summing over all $N$ pairs, the coarse-kernel constancy ensures $\sum_{k=0}^{N-1}|f_N(\tau_{2k})|^2$ equals the coarse-grid frame sum, which by induction is $N\|f_N\|^2$. Therefore
\[
\sum_{n=0}^{2N-1} |f(\tau_n)|^2 = 2N\,\|f_N\|^2 + 2N \sum_{m=N}^{2N-1}|c_m|^2 = 2N\,\|f\|^2. \qedhere
\]
\end{proof}

\begin{corollary}[Haar consistency]\label{cor:haar}
Algorithm~\ref{alg:adapted} applied to Haar wavelets produces the midpoint grid, which is one instance of the semi-uniform family of Theorem~\ref{thm:haar}.
\end{corollary}

\begin{proof}
At each scale $m \in \{0, \ldots, J\}$, the $2^m$ Haar wavelets $\{\psi_{m,n}\}_{n=0}^{2^m-1}$ have disjoint supports partitioning $[0,1]$ into sub-intervals of length $2^{-m}$, with $|\psi_{m,n}(x)|^2 = 2^m$ on their support. Summing over the scaling function $\psi_0 = 1$ and scales $m = 0, \ldots, J$ gives $e(x) = K_N(x,x) = 1 + \sum_{m=0}^{J} 2^m = 2^{J+1} = N$ for all $x \in [0,1)$. Hence the density $p(x) = 1$ is uniform, the CDF is $P(x) = x$, and the quantiles of Eq.~\eqref{eq:quantile} reduce to $\tau_m = (m + \tfrac{1}{2})/M$, the midpoints of $M$ equal sub-intervals of $[0,1]$. Since the Haar basis is piecewise constant on each finest-scale sub-interval, the sampling matrix $\boldsymbol{\Phi}$ is invariant to the exact position within each sub-interval, so Theorem~\ref{thm:haar} guarantees tightness for any such placement.
\end{proof}

Corollary~\ref{cor:haar} demonstrates that the adapted algorithm is \textit{consistent}, in that it automatically recovers a valid tight-frame grid from the optimal Haar family without requiring any wavelet-specific logic. The algorithm's non-trivial behavior emerges precisely for wavelets where $e(x)$ is non-constant, which is when adapted sampling is needed.

\subsection{Near-tight weighted frame}\label{sec:weighted}

Theorem~\ref{thm:haar} shows that for Haar wavelets the unweighted frame operator $S = \boldsymbol{\Phi}^\top\boldsymbol{\Phi}$ satisfies $S = NI$, a tight frame with $\kappa = 1$. Can this result be extended to general wavelets?

For non-Haar wavelets, the adapted grid is non-uniform, meaning that the local spacing satisfies $\Delta x_m \approx N/(M\,e(\tau_m))$ and regions of high energy receive more closely spaced samples. The unweighted frame operator $S = \sum_m \boldsymbol{\psi}(\tau_m)\boldsymbol{\psi}(\tau_m)^\top$ therefore approximates not the orthonormality integral $\int \boldsymbol{\psi}\boldsymbol{\psi}^\top\,dx = I$, but the energy-weighted integral $\frac{M}{N}\int e(x)\,\boldsymbol{\psi}(x)\boldsymbol{\psi}(x)^\top\,dx$, which is generally not proportional to~$I$. For Haar, $e(x) = N$ is constant and the two integrals coincide; for all other wavelets, they do not.

To recover a frame operator that approximates the identity, we attach quadrature weights to the samples. Define the \textit{weighted} frame operator
\begin{equation}\label{eq:Sw}
S_w = \sum_{m=0}^{M-1} w_m\,\boldsymbol{\psi}(\tau_m)\,\boldsymbol{\psi}(\tau_m)^\top,
\end{equation}
where $w_m = P^{-1}\!\big(\frac{m+1}{M}\big) - P^{-1}\!\big(\frac{m}{M}\big)$ is the spatial width of the $m$-th CDF bin, i.e., the distance between the CDF-quantile boundaries surrounding sample $\tau_m$. With these weights, $S_w$ becomes a midpoint-rule Riemann sum for $\int_0^L \boldsymbol{\psi}(x)\boldsymbol{\psi}(x)^\top\,dx = I_N$. For continuous compactly supported wavelets, $e(x)$ vanishes at the endpoints of $[0, L]$; throughout this section and Section~\ref{sec:nondegen}, $e_{\min} > 0$ is understood over the effective support (excluding the negligible near-zero boundary tails where no quantile samples are placed). Theorem~\ref{thm:weighted} makes the near-tightness of $S_w$ precise.

\begin{theorem}[Near-tight weighted frame]\label{thm:weighted}
Let $\{\psi_n\}_{n=0}^{N-1}$ be an orthonormal basis for $V_N$ with $e_{\min} = \min_{x} e(x) > 0$. Let $\mathcal{T} = \{\tau_m\}$ be the adapted grid from Algorithm~\ref{alg:adapted} with $M$ samples, and let $w_m$ be the CDF-bin widths in Eq.~\eqref{eq:Sw}. Define $\rho(u) = \frac{N}{e(P^{-1}(u))}$, $h_{jk}(u) = \psi_j\big(P^{-1}(u)\big)\,\psi_k\big(P^{-1}(u)\big)$, and
\begin{equation}\label{eq:Gamma}
\Gamma_1 = \max_{0 \le j,k < N} \|h'_{jk}\|_\infty, \qquad \Gamma_2 = \max_{0 \le j,k < N} \|h''_{jk}\|_\infty.
\end{equation}
If $\Gamma_1, \Gamma_2, \|\rho'\|_\infty < \infty$, then
\begin{equation}\label{eq:weighted_bound}
\|S_w - I_N\|_2 \le \frac{N}{24\,M^2}\left(\frac{N\,\Gamma_2}{e_{\min}} + 2\,\Gamma_1\,\|\rho'\|_\infty\right) \triangleq \varepsilon,
\end{equation}
and for $\varepsilon < 1$, the weighted frame bounds satisfy
\[
1 - \varepsilon \le A_w \le B_w \le 1 + \varepsilon, \qquad \kappa(S_w) \le \frac{1 + \varepsilon}{1 - \varepsilon}.
\]
When $\varepsilon \ge 1$ the frame bounds are vacuous, but the norm bound in Eq.~\eqref{eq:weighted_bound} remains valid and the $O(1/M^2)$ decay guarantees $\varepsilon < 1$ for $M$ sufficiently large.
\end{theorem}

\begin{proof}
Orthonormality of $\{\psi_n\}$ gives the integral identity
\begin{equation}\label{eq:ortho_integral}
\int_0^L \psi_j(x)\,\psi_k(x)\,dx = \delta_{jk},
\end{equation}
and in particular $\int_0^L e(x)\,dx = \sum_{n=0}^{N-1}\|\psi_n\|^2 = N$, so the normalized energy density in Eq.~\eqref{eq:density} is $p(x) = e(x)/N$. Substituting the change of variable $u = P(x)$ gives $dx = du/p(P^{-1}(u)) = \rho(u)\,du$ with $\rho(u) = N/e(P^{-1}(u))$, so
\begin{equation}\label{eq:cdf_integral}
(I_N)_{jk} = \delta_{jk} = \int_0^1 h_{jk}(u)\,\rho(u)\,du.
\end{equation}

We consider the $(j,k)$ entry of the weighted frame operator (Eq.~\eqref{eq:Sw}). Since $\tau_m = P^{-1}(u_m)$ with $u_m = (m+\tfrac{1}{2})/M$, we have $\psi_j(\tau_m)\,\psi_k(\tau_m) = h_{jk}(u_m)$ and $w_m = \int_{I_m} \rho(u)\,du$ over $I_m = [m/M, (m+1)/M]$. Thus
\[
(S_w)_{jk} = \sum_{m=0}^{M-1} h_{jk}(u_m) \int_{I_m} \rho(u)\,du.
\]
Comparing with Eq.~\eqref{eq:cdf_integral}, the quadrature error on subinterval $I_m$ is
\[
E_m = \int_{I_m} \big[h_{jk}(u) - h_{jk}(u_m)\big]\,\rho(u)\,du.
\]
By Taylor's theorem around the midpoint $u_m$ (as in midpoint quadrature analysis~\cite{atkinson}),
\[
h_{jk}(u) - h_{jk}(u_m) = h'_{jk}(u_m)(u - u_m) + \tfrac{1}{2}h''_{jk}(\xi_u)(u - u_m)^2
\]
for some $\xi_u$ between $u_m$ and $u$. Since $\int_{I_m} (u - u_m)\,\rho(u_m)\,du = 0$ by symmetry, the linear term satisfies
\[
\begin{aligned}
\left|h'_{jk}(u_m)\int_{I_m} (u - u_m)\,\rho(u)\,du\right|
&= \left|h'_{jk}(u_m)\int_{I_m} (u - u_m)\big[\rho(u) - \rho(u_m)\big]\,du\right| \\
&\le \Gamma_1\,\|\rho'\|_\infty \int_{I_m} (u - u_m)^2\,du = \frac{\Gamma_1\,\|\rho'\|_\infty}{12\,M^3}.
\end{aligned}
\]
Bounding the second-order remainder using $\|\rho\|_\infty \le N/e_{\min}$ yields
\[
\left|\frac{1}{2}\int_{I_m} h''_{jk}(\xi_u)(u - u_m)^2\,\rho(u)\,du\right| \le \frac{\Gamma_2\,N}{2\,e_{\min}} \int_{I_m} (u - u_m)^2\,du = \frac{N\,\Gamma_2}{24\,M^3\,e_{\min}}.
\]
Summing $|E_m|$ over $m = 0, \ldots, M-1$ gives
\[
|(S_w - I_N)_{jk}| \le \frac{1}{24\,M^2}\left(\frac{N\,\Gamma_2}{e_{\min}} + 2\,\Gamma_1\,\|\rho'\|_\infty\right).
\]
Since $S_w - I_N$ is an $N \times N$ symmetric matrix, $\|S_w - I_N\|_2 \le N \cdot \max_{j,k} |(S_w - I_N)_{jk}|$, yielding Eq.~\eqref{eq:weighted_bound}. The frame bound consequences follow from $A_w = \lambda_{\min}(S_w) \ge 1 - \|S_w - I_N\|_2$ and $B_w = \lambda_{\max}(S_w) \le 1 + \|S_w - I_N\|_2$.
\end{proof}

\begin{corollary}[Haar recovery]\label{cor:haar_weighted}
For Haar wavelets, when $M$ is an integer multiple of $N$ ($M = kN$ for $k \in \mathbb{N}$), $\Gamma_1 = \Gamma_2 = 0$ on every open bin and $S_w = I_N$ exactly. Since the CDF-bin widths are uniform ($w_m = 1/M$ for all $m$), the weighted operator reduces to $S_w = \frac{1}{M}\,S$, recovering Theorem~\ref{thm:haar}.
\end{corollary}

\begin{proof}
Since $e(x) = N$ is constant on $[0,1]$, $P(x) = x$, $\rho(u) = 1$ ($\|\rho'\|_\infty = 0$), and $w_m = 1/M$ for all $m$. When $M = kN$, the CDF-bin boundaries $m/M$ refine the dyadic partition $\{j/N\}$, so each Haar product $h_{jk}(u) = \psi_j(u)\,\psi_k(u)$ is constant on the interior of every bin $I_m$. All derivatives vanish within each bin ($\Gamma_1 = \Gamma_2 = 0$), giving $\varepsilon = 0$ and $S_w = \frac{1}{M}\,S = I_N$. For $M = N$, this gives $S = NI_N$, recovering Theorem~\ref{thm:haar}.
\end{proof}

\begin{corollary}[Asymptotic tightness]\label{cor:asymptotic}
For any compactly supported orthogonal wavelet with $\Gamma_1, \Gamma_2, \|\rho'\|_\infty < \infty$ and $e_{\min} > 0$,
\[
\kappa(S_w) - 1 = O\!\left(\frac{N^2}{M^2}\right) \quad \text{as } M \to \infty \text{ (for fixed $N$)}.
\]
\end{corollary}

Corollary~\ref{cor:asymptotic} establishes that the weighted frame operator is asymptotically tight as the oversampling ratio grows.

\begin{corollary}[Unweighted bound]\label{cor:unweighted}
Let $w_{\min} = \min_m w_m$ and $w_{\max} = \max_m w_m$. The Loewner ordering $w_{\min}\,S \preceq S_w \preceq w_{\max}\,S$ gives
\[
\kappa(S) \le \kappa(S_w) \cdot \frac{w_{\max}}{w_{\min}} \le \kappa(S_w) \cdot \frac{e_{\max}}{e_{\min}},
\]
connecting the weighted near-tightness bound to the unweighted condition number $\kappa(S)$ reported in Table~\ref{tab:results}.
\end{corollary}

\begin{proof}
Since $S = \sum_m \boldsymbol{\psi}(\tau_m)\boldsymbol{\psi}(\tau_m)^\top$ and $S_w = \sum_m w_m\,\boldsymbol{\psi}(\tau_m)\boldsymbol{\psi}(\tau_m)^\top$, each rank-one term satisfies $w_{\min}\,\boldsymbol{\psi}(\tau_m)\boldsymbol{\psi}(\tau_m)^\top \preceq w_m\,\boldsymbol{\psi}(\tau_m)\boldsymbol{\psi}(\tau_m)^\top \preceq w_{\max}\,\boldsymbol{\psi}(\tau_m)\boldsymbol{\psi}(\tau_m)^\top$. Summing over $m$ gives $w_{\min}\,S \preceq S_w \preceq w_{\max}\,S$. Therefore $\lambda_{\max}(S_w) \le w_{\max}\,\lambda_{\max}(S)$ and $\lambda_{\min}(S_w) \ge w_{\min}\,\lambda_{\min}(S)$, yielding $\kappa(S) \le \kappa(S_w) \cdot w_{\max}/w_{\min}$. Moreover, from $w_m = \int_{m/M}^{(m+1)/M} \frac{N}{e(P^{-1}(u))}\,du$, we have $\frac{N}{M\,e_{\max}} \le w_m \le \frac{N}{M\,e_{\min}}$ for all $m$, so $w_{\max}/w_{\min} \le e_{\max}/e_{\min}$.
\end{proof}

\begin{remark}[Regularity requirements]\label{rem:regularity}
The full $O(1/M^2)$ bound in Theorem~\ref{thm:weighted} requires $h_{jk} \in C^2([0,1])$ and $\rho \in C^1([0,1])$, which depend on the H\"older regularity exponent $\alpha$ of the wavelet~\cite{daubechies}:
\begin{itemize}
\item For wavelets with $\alpha \ge 2$ (such as db6, $\alpha \approx 2.15$, and higher orders), the basis functions are $C^2$ and the full $O(1/M^2)$ bound applies.
\item For wavelets with $1 < \alpha < 2$ (such as db3, $\alpha \approx 1.08$, and db4, $\alpha \approx 1.61$), the basis functions belong to $C^{1,\alpha-1}$, and Taylor expansion to first order with H\"older remainder yields an error bound of $O(1/M^{1+\alpha})$.
\item For wavelets with $0 < \alpha < 1$ (such as db2, $\alpha \approx 0.55$, and coif1, $\alpha \approx 0.65$), which are H\"older continuous but not differentiable, $|h_{jk}(u) - h_{jk}(u_m)| \le C\,|u - u_m|^\alpha$ yields $O(1/M^\alpha)$.
\end{itemize}
In all cases, $\varepsilon(M) \to 0$ as $M \to \infty$, ensuring asymptotic tightness.
\end{remark}

\subsection{Full rank and spacing bound}\label{sec:nondegen}

Using Theorem~\ref{thm:weighted} and the quantile construction of Algorithm~\ref{alg:adapted}, we now bound the inter-sample spacing of the adapted grid and establish when the sampling matrix $\boldsymbol{\Phi}$ has full column rank (guaranteeing reconstructibility).

\begin{proposition}[Spacing and non-degeneracy]\label{prop:nondegen}
Let $\{\psi_n\}_{n=0}^{N-1}$ be an orthonormal basis for $V_N$ with $e_{\min} = \min_{x} e(x) > 0$ and $e_{\max} = \max_{x} e(x)$. For the adapted grid $\mathcal{T} = \{\tau_m\}_{m=0}^{M-1}$ of Algorithm~\ref{alg:adapted}:
\begin{enumerate}
\item Each probability bin $B_m = [P^{-1}(\tfrac{m}{M}),\, P^{-1}(\tfrac{m+1}{M})]$ has energy mass $\int_{B_m} e(x)\,dx = N/M$, and the maximum inter-sample spacing is at most
\begin{equation}\label{eq:spacing}
\Delta_{\max} \le \frac{N}{M \cdot e_{\min}} \le \frac{L \cdot e_{\max}}{M \cdot e_{\min}}.
\end{equation}
\item Whenever $M \ge N$ is such that the quadrature error $\varepsilon$ in Theorem~\ref{thm:weighted} satisfies $\varepsilon < 1$, the sampling matrix $\boldsymbol{\Phi}$ has full column rank and the lower frame bound (Eq.~\eqref{eq:frame}) satisfies
\[
A = \lambda_{\min}(S) \ge \frac{1 - \varepsilon}{w_{\max}} \ge \frac{M \cdot e_{\min}}{N}\,(1 - \varepsilon) > 0.
\]
\end{enumerate}
\end{proposition}

\begin{proof}
\textit{(1)} By orthonormality of $\{\psi_n\}$, the total kernel energy is $\int_0^L e(x)\,dx = \sum_{n=0}^{N-1}\|\psi_n\|^2 = N$. Algorithm~\ref{alg:adapted} places samples at quantiles of $P(x) = \int_0^x p(t)\,dt$ with $p(x) = e(x)/N$, so each $1/M$ probability interval carries energy mass $N/M$. Since $p(x) \ge e_{\min}/N$, the spatial width of any $1/M$ probability interval is at most
\[
\frac{1/M}{e_{\min}/N} = \frac{N}{M \cdot e_{\min}} \le \frac{L \cdot e_{\max}}{M \cdot e_{\min}}.
\]

\textit{(2)} By Theorem~\ref{thm:weighted}, when $\varepsilon < 1$ the weighted frame operator $S_w$ satisfies $\lambda_{\min}(S_w) \ge 1 - \varepsilon > 0$. Since $w_m \le \Delta_{\max} \le N/(M e_{\min})$, the Loewner ordering $S_w \preceq w_{\max}\,S$ from Corollary~\ref{cor:unweighted} implies $\lambda_{\min}(S) \ge \lambda_{\min}(S_w)/w_{\max} \ge (1-\varepsilon)/w_{\max} > 0$, so $\boldsymbol{\Phi}$ has full column rank. \qedhere
\end{proof}

For Haar wavelets, $e_{\min} = e_{\max} = N$, and the bound in Eq.~\eqref{eq:spacing} reduces to $\Delta_{\max} = L/M = 1/M$, which is the uniform spacing. Unlike polynomial spaces (which form Chebyshev systems), wavelet subspaces have locally supported basis functions: a necessary Schoenberg--Whitney-type condition for full column rank at $M \ge N$ is that every finest-scale wavelet support contains at least one sample point. For wavelets with $e_{\min} \approx 0$ in the support tail (e.g., db4), uniform sampling places points where $e(x) \approx 0$ and leaves fine-scale supports unsampled, producing a rank-deficient $\boldsymbol{\Phi}$. The adapted grid, by construction, equalizes the energy mass $N/M$ across bins, concentrating samples in high-energy regions and avoiding the degenerate tail.

%% ====================================================================
\section{Numerical results}\label{sec:results}
%% ====================================================================

We test five orthogonal wavelet families (db2, db4, db6, coif1, sym4) with $N = 8$ basis functions and compare uniform vs.\ adapted sampling at $M = N$, $2N$, and $4N$. All experiments use $n_{\mathrm{grid}} = 10{,}000$ for the CDF discretization.

\begin{figure}[t]
\centering
\includegraphics[width=\textwidth]{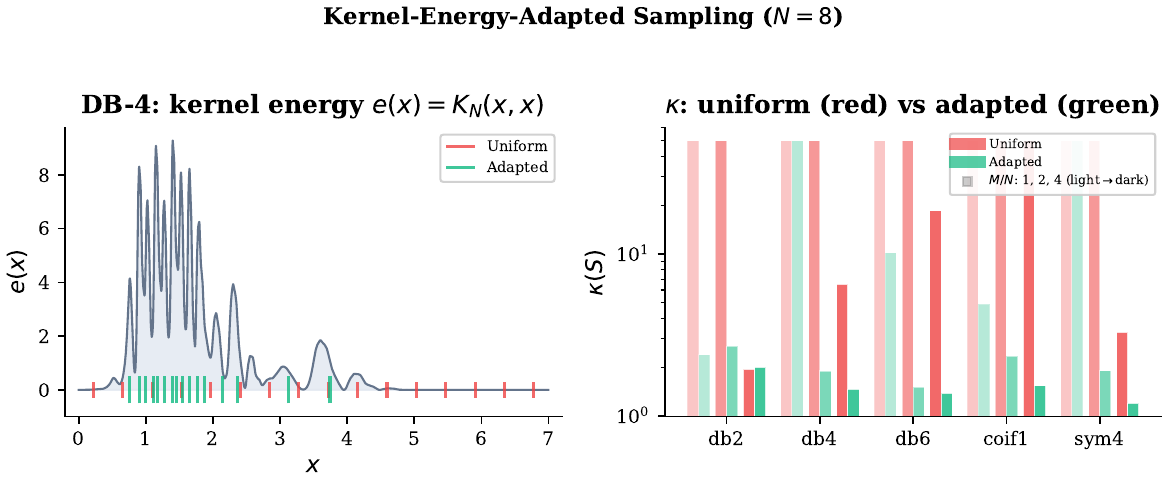}
\caption{Left: kernel energy $e(x) = K_N(x,x)$ for the db4 wavelet ($N = 8$), with adapted sample locations (green) and uniform sample locations (red). The adapted grid places more samples in regions of high energy and avoids the near-zero tail. Right: condition number $\kappa(S)$ for several wavelet families at sampling rates $M/N = 1, 2, 4$ (lighter to darker bars), comparing uniform and adapted placement.}
\label{fig:energy}
\end{figure}

\begin{remark}[Evaluation domain]\label{rem:domain}
In Sections~\ref{sec:kappa}--\ref{sec:recon} (Tables~\ref{tab:results}--\ref{tab:scaling} and Figs.~\ref{fig:energy}--\ref{fig:recon}), the wavelet basis of Definition~\ref{def:haar} is evaluated directly on the native support $[0, L]$. In Section~\ref{sec:weighted_results} (Table~\ref{tab:weighted} and Figs.~\ref{fig:weighted_db4}--\ref{fig:weighted_summary}), where we validate the quadrature identity $\int \boldsymbol{\psi}(x)\boldsymbol{\psi}(x)^\top\,dx = I_N$ of Theorem~\ref{thm:weighted}, the MRA pyramid basis is constructed using only interior translates (basis functions whose full support lies within the evaluation interval) to avoid boundary truncation and preserve exact cross-level orthogonality. For non-Haar wavelets, this uses the wider evaluation domain $[0, 3L]$ (while $[0, L]$ suffices for Haar), which accounts for the different numerical values of $\kappa(S)$ between Tables~\ref{tab:results} and~\ref{tab:weighted}.
\end{remark}

\subsection{Condition number comparison}\label{sec:kappa}

Table~\ref{tab:results} displays the condition number $\kappa(S) = \lambda_{\max}(S)/\lambda_{\min}(S)$ for both sampling schemes on $[0, L]$. At critical sampling ($M = N$), uniform placement on $[0, L]$ produces near-singular frames ($\kappa > 10^5$) for all non-Haar wavelets, rendering reconstruction impossible. Adapted placement achieves $\kappa < 5$ for db2 and coif1, and $\kappa \approx 219$ for db4, a reduction of three to five orders of magnitude.

At moderate oversampling ($M = 2N$), uniform sampling \textit{still} fails catastrophically for several wavelets (db6: $\kappa \approx 10^5$; sym4: $\kappa \approx 2.6 \times 10^5$), while adapted sampling yields $\kappa < 3$ across all families. At $M = 4N$, both methods produce well-conditioned systems, but the adapted scheme retains a consistent advantage.

\begin{table}[t]
\centering
\caption{Condition number $\kappa(S)$ for uniform vs.\ adapted sampling on $[0, L]$ ($N=8$).}
\label{tab:results}
\begin{tabular}{@{}lcrrr@{}}
\toprule
\textbf{Wavelet} & $M$ & $\kappa_{\text{unif}}$ & $\kappa_{\text{adapt}}$ & \textbf{Ratio} \\
\midrule
db2  & $N$  & $>10^5$ & 2.4 & $>$40\,000$\times$ \\
db2  & $2N$ & 104 & 2.7 & 39$\times$ \\
db2  & $4N$ & 2.0 & 2.0 & 1$\times$ \\[3pt]
db4  & $N$  & $>10^5$ & 219 & $>$450$\times$ \\
db4  & $2N$ & 3\,435 & 1.9 & 1\,807$\times$ \\
db4  & $4N$ & 6.5 & 1.5 & 4$\times$ \\[3pt]
db6  & $N$  & $>10^5$ & 10.2 & $>$9\,800$\times$ \\
db6  & $2N$ & 110\,681 & 1.5 & 73\,000$\times$ \\
db6  & $4N$ & 18.5 & 1.4 & 13$\times$ \\[3pt]
coif1 & $N$ & $>10^5$ & 4.9 & $>$20\,000$\times$ \\
coif1 & $2N$ & 6\,487 & 2.3 & 2\,766$\times$ \\
coif1 & $4N$ & 238 & 1.5 & 154$\times$ \\[3pt]
sym4  & $N$ & $>10^5$ & 401 & $>$250$\times$ \\
sym4  & $2N$ & 260\,411 & 1.9 & $>$136\,000$\times$ \\
sym4  & $4N$ & 3.3 & 1.2 & 3$\times$ \\
\bottomrule
\end{tabular}
\end{table}

For Haar wavelets, the energy profile is constant, so both schemes coincide and $\kappa = 1$ at all sampling rates, consistent with Theorem~\ref{thm:haar}.

\subsection{Scaling with subspace dimension}\label{sec:scaling}

Table~\ref{tab:scaling} examines how $\kappa$ behaves as the subspace dimension $N$ grows, at moderate oversampling $M = 2N$. Uniform sampling degrades rapidly: $\kappa > 10^5$ for $N \ge 16$ across all wavelet families. Adapted sampling remains well-conditioned: $\kappa < 4.3$ for all wavelets up to $N = 64$, confirming that the benefit of adapted placement persists, and becomes more critical at higher dimensions.

\begin{table}[t]
\centering
\caption{$\kappa(S)$ vs.\ subspace dimension $N$ at $M = 2N$ on $[0, L]$.}
\label{tab:scaling}
\begin{tabular}{@{}lcrr@{}}
\toprule
\textbf{Wavelet} & $N$ & $\kappa_{\text{unif}}$ & $\kappa_{\text{adapt}}$ \\
\midrule
db4  &  8 & 3\,435 & 1.9 \\
db4  & 16 & $>10^5$ & 1.9 \\
db4  & 32 & $>10^5$ & 2.2 \\
db4  & 64 & $>10^5$ & 3.2 \\[3pt]
coif1 &  8 & 6\,487 & 2.3 \\
coif1 & 16 & $>10^5$ & 2.9 \\
coif1 & 32 & $>10^5$ & 3.2 \\
coif1 & 64 & $>10^5$ & 4.3 \\
\bottomrule
\end{tabular}
\end{table}

\subsection{Reconstruction at critical sampling}\label{sec:recon}

\begin{figure}[t]
\centering
\includegraphics[width=\textwidth]{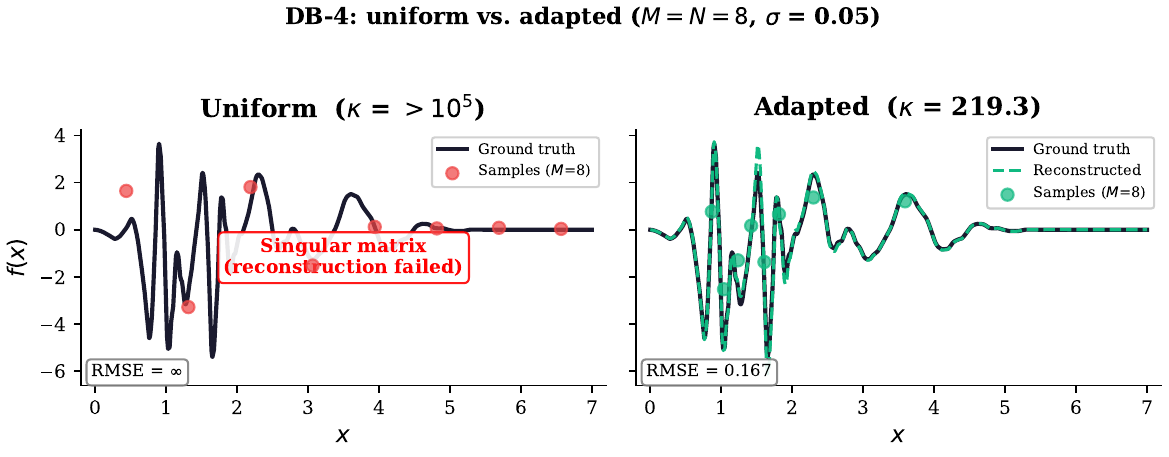}
\caption{DB-4 reconstruction at critical sampling $M = N = 8$ with noise ($\sigma = 0.05$). Left: uniform sampling produces a singular frame operator and reconstruction fails. Right: adapted sampling ($\kappa \approx 219$) achieves RMSE $= 0.167$.}
\label{fig:recon}
\end{figure}

To demonstrate that the conditioning improvement translates into practical reconstruction quality, Fig.~\ref{fig:recon} compares signal recovery for db4 at critical sampling $M = N = 8$ with additive Gaussian noise ($\sigma = 0.05$). With uniform sampling, the frame operator is singular ($\kappa > 10^5$) and reconstruction via the pseudo-inverse fails entirely. With adapted sampling ($\kappa \approx 219$), the same $M = N$ samples yield a faithful reconstruction with RMSE $= 0.167$.

This is the central practical result: adapted sampling enables stable reconstruction at rates where uniform sampling renders reconstruction not merely inaccurate but impossible.

\subsection{Weighted frame validation}\label{sec:weighted_results}

Table~\ref{tab:weighted} displays the weighted condition number $\kappa(S_w)$ alongside the unweighted $\kappa(S)$ for adapted sampling at several oversampling ratios. As $M/N$ grows, the weighted operator converges toward tightness: at $M = 8N$, all wavelets achieve $\kappa(S_w) \le 2.4$ and $\|S_w - I\| \le 0.45$, confirming the asymptotic tightness predicted by Corollary~\ref{cor:asymptotic}. For Haar, $\kappa(S_w) = 1$ at all tested rates, consistent with Corollary~\ref{cor:haar_weighted}.

\begin{table}[t]
\centering
\caption{Weighted vs.\ unweighted condition numbers for adapted sampling on the interior-translate domain $[0, 3L]$ ($N=8$; see Remark~\ref{rem:domain}).}
\label{tab:weighted}
\begin{tabular}{@{}lcrrr@{}}
\toprule
\textbf{Wavelet} & $M$ & $\kappa(S)$ & $\kappa(S_w)$ & $\|S_w - I\|$ \\
\midrule
haar  & $N$  & 1.00 & 1.00 & $<10^{-3}$ \\
haar  & $8N$ & 1.00 & 1.00 & $<10^{-3}$ \\[3pt]
db2   & $2N$ & 40.7 & 25.6 & 1.61 \\
db2   & $4N$ & 1.8  & 2.6  & 0.65 \\
db2   & $8N$ & 2.4  & 2.4  & 0.45 \\[3pt]
db4   & $2N$ & 9.1  & 8.7  & 0.88 \\
db4   & $4N$ & 3.1  & 4.2  & 0.78 \\
db4   & $8N$ & 1.5  & 1.3  & 0.13 \\[3pt]
db6   & $2N$ & 55.4 & 57.5 & 1.27 \\
db6   & $4N$ & 4.6  & 4.5  & 0.77 \\
db6   & $8N$ & 1.3  & 1.3  & 0.21 \\[3pt]
coif1 & $2N$ & 94.4 & 93.1 & 1.32 \\
coif1 & $4N$ & 3.8  & 2.5  & 0.59 \\
coif1 & $8N$ & 3.3  & 1.4  & 0.24 \\[3pt]
sym4  & $2N$ & 567.8 & 547.4 & 2.03 \\
sym4  & $4N$ & 2.1  & 1.9  & 0.35 \\
sym4  & $8N$ & 1.6  & 1.4  & 0.23 \\
\bottomrule
\end{tabular}
\end{table}

The weighted frame operator also enables an $O(MN)$ reconstruction method: $\hat{\mathbf{c}} = \boldsymbol{\Phi}^\top W \mathbf{y}$, where $W = \mathrm{diag}(w_0, \ldots, w_{M-1})$. This is a numerical quadrature for the coefficient integral $c_k = \int_0^L f(x)\,\psi_k(x)\,dx$, and equals $S_w\,\mathbf{c}$ in the noiseless case. When $S_w \approx I$, the reconstruction is near-exact without matrix inversion. The pseudo-inverse $\hat{\mathbf{c}}_{\mathrm{pinv}} = (\boldsymbol{\Phi}^\top\boldsymbol{\Phi})^{-1}\boldsymbol{\Phi}^\top\mathbf{y}$ has zero bias but costs $O(MN^2)$ and fails when $\kappa(S) = \infty$.

\begin{figure}[t]
\centering
\includegraphics[width=\textwidth]{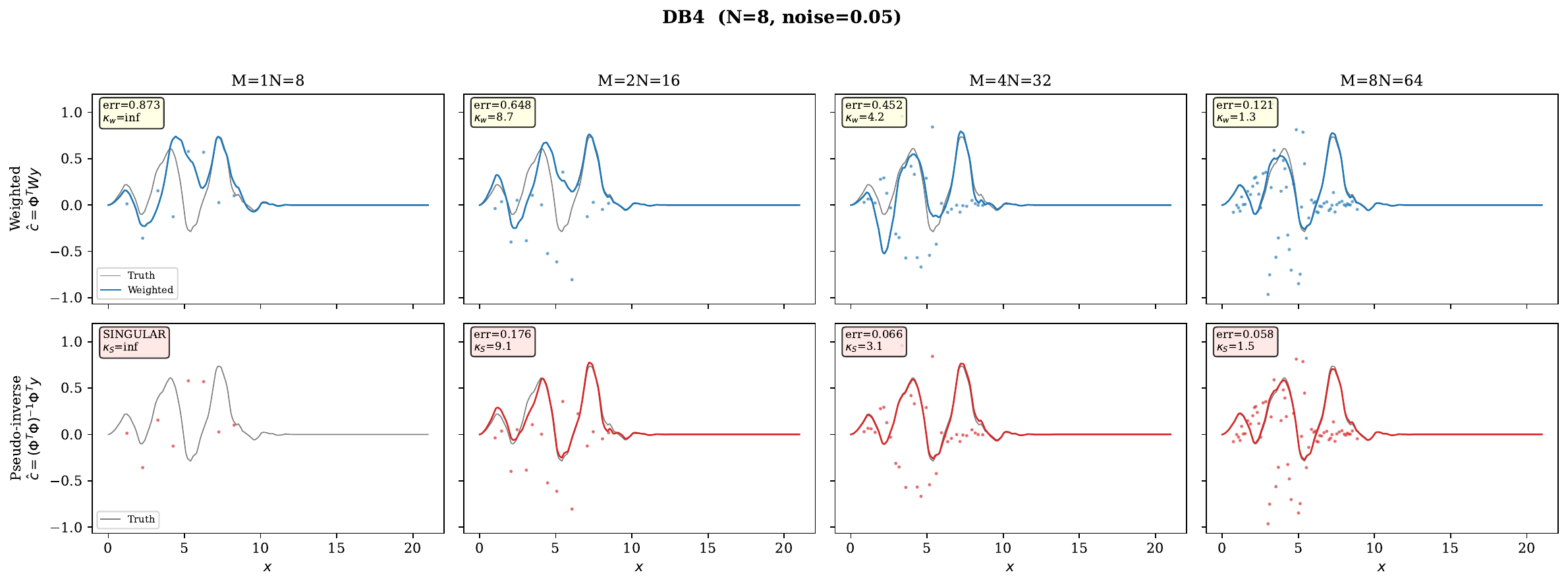}
\caption{DB-4 reconstruction: weighted (top row) vs.\ pseudo-inverse (bottom row) at $M/N = 1, 2, 4, 8$. The weighted method works at critical sampling where the pseudo-inverse is singular, but has visible bias that diminishes with oversampling.}
\label{fig:weighted_db4}
\end{figure}

\begin{figure}[t]
\centering
\includegraphics[width=\textwidth]{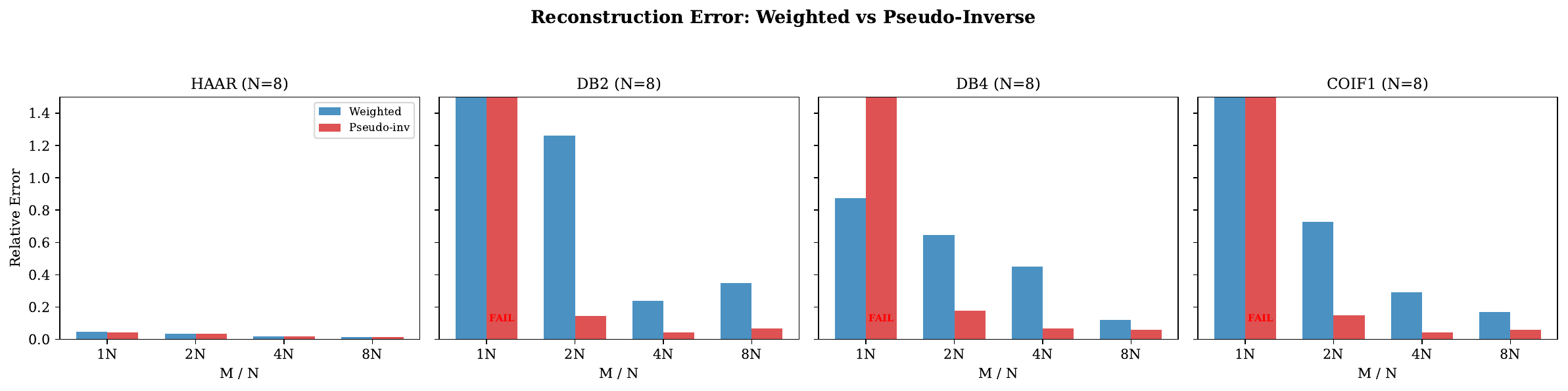}
\caption{Relative reconstruction error for weighted vs.\ pseudo-inverse across wavelet families and oversampling ratios. The pseudo-inverse is uniformly better when it exists (zero bias), but the weighted method provides a fast $O(MN)$ alternative with bounded error.}
\label{fig:weighted_summary}
\end{figure}

Fig.~\ref{fig:weighted_db4} compares the two methods for db4 across oversampling ratios. At $M = N$, the pseudo-inverse is singular and fails; the weighted method still produces a (biased) estimate. As $M/N$ grows, both methods converge, with the pseudo-inverse achieving lower error due to its zero-bias property. Fig.~\ref{fig:weighted_summary} summarizes the trade-off across all wavelet families.

%% ====================================================================
\section{Discussion and conclusion}\label{sec:conclusion}
%% ====================================================================

We have shown that kernel-energy-adapted sampling, which places samples at quantiles of the reproducing kernel diagonal, dramatically improves the conditioning of wavelet sampling frames, especially at or near the critical rate. The method is a deterministic $O(n_{\mathrm{grid}} \cdot N)$ instantiation of leverage-score/Christoffel-function sampling tailored to wavelet RKHS, where the compact support and filter structure create extreme energy non-uniformity that uniform grids cannot accommodate. The algorithm is simple to implement, requires no iterative optimization, and provably reduces to the optimal uniform sampling for Haar wavelets.

Four aspects deserve discussion:

\paragraph{Asymptotic tightness.}
Theorem~\ref{thm:weighted} establishes that the weighted frame operator converges to the identity as $M/N \to \infty$: Corollary~\ref{cor:asymptotic} gives $\kappa(S_w) - 1 = O(N^2/M^2)$, and Corollary~\ref{cor:unweighted} connects this to the unweighted operator with the energy ratio $e_{\max}/e_{\min}$ as a multiplicative factor. The numerical results in Table~\ref{tab:weighted} confirm this behavior: $\kappa(S_w) \le 2.4$ for all wavelets at $M = 8N$.

\paragraph{Weighted reconstruction.}
The near-tight weighted frame enables an $O(MN)$ reconstruction path: $\hat{\mathbf{c}} = \boldsymbol{\Phi}^\top W \mathbf{y}$ has bias $(S_w - I)\mathbf{c}$ bounded by Theorem~\ref{thm:weighted}, while the pseudo-inverse $\hat{\mathbf{c}}_{\mathrm{pinv}} = (\boldsymbol{\Phi}^\top\boldsymbol{\Phi})^{-1}\boldsymbol{\Phi}^\top\mathbf{y}$ has zero bias but costs $O(MN^2)$. A hybrid approach uses weighted reconstruction as an initial guess and refines via the Neumann iteration $\mathbf{c}^{(k+1)} = \mathbf{c}^{(k)} + \boldsymbol{\Phi}^\top W(\mathbf{y} - \boldsymbol{\Phi}\,\mathbf{c}^{(k)})$, which converges at rate $\|I - S_w\|$, exactly the quantity bounded by the theorem.

\paragraph{Optimality gap.}
While the adapted grid dramatically improves conditioning compared to uniform sampling, it is not provably optimal among all deterministic designs. The gap between the adapted grid's $\kappa$ and the infimum over all $M$-point designs remains an open question. We conjecture that the adapted grid is near-optimal in the sense of $\kappa$-minimization, but a proof would require tools from potential theory or optimal transport.

\paragraph{Extension to higher dimensions.}
The CDF-quantile approach extends naturally to product domains via tensor-product wavelets, but the energy non-uniformity becomes more extreme in higher dimensions. Efficient computation of the multi-dimensional CDF and its quantiles is a practical challenge that merits investigation.

Extensions of the wavelet RKHS framework, including the operator-theoretic perspective, Neumann series reconstruction and the connection to the fast wavelet transform~\cite{mallat}, are directions for future work.

\medskip\noindent\begin{minipage}{\textwidth}
\textbf{Declarations of interest:} none.

\medskip\noindent\textbf{Declaration of generative AI and AI-assisted technologies in the manuscript preparation process:} During the preparation of this work, the authors used AI-assisted tools in order to assist with code debugging, mathematical verification, and language editing. After using these tools, the authors reviewed and edited the content as needed and take full responsibility for the content of the published article.
\end{minipage}

%% ====================================================================
%% References
%% ====================================================================

\end{document}